\documentclass{amsart}
 
\usepackage{amsmath,amssymb,amsthm,graphicx,xcolor, float}
\usepackage{dsfont}
\usepackage{algorithm}
\usepackage{algpseudocode}
\usepackage{subcaption}
\usepackage[OT1]{fontenc}
\usepackage{hyperref}
 
\hypersetup{
    colorlinks=true,
    linkcolor=blue,     
    citecolor=blue,
    filecolor=magenta,   
    urlcolor=blue,     
    pdftitle={Bound-Optimized Randomized Kaczmarz for Least-Squares Problems},
}
 
\newtheorem{theorem}{Theorem}[section]

\newtheorem{corollary}[theorem]{Corollary}

\theoremstyle{definition}

\theoremstyle{remark}
\newtheorem{remark}[theorem]{Remark}
 
\DeclareMathOperator*{\argmin}{argmin}

\DeclareMathOperator{\range}{range}

\DeclareMathOperator{\err}{err}

\newcommand{\ZZ}{\mathbb Z}
\newcommand{\RR}{\mathbb R}

\newcommand{\EE}{\mathbb E}
\newcommand{\NN}{\mathbb N}
\newcommand{\aik}{\vec{a}_{i_k}}

\newcommand{\vect}[1]{\boldsymbol{#1}}
 
\renewcommand{\vec}{\vect}

\title[Bound-Optimized Randomized Kaczmarz]{Bound-Optimized Randomized Kaczmarz for Least-Squares Problems}
\author{Wyatt Whiting}
\email{whitinwy@oregonstate.edu}
\begin{document}
 
\begin{abstract}
    We study a relaxed Randomized Kaczmarz (RK) method for inconsistent least-squares problems whose learning rate is chosen at each step to minimize an upper bound on the expected squared error. The resulting method converges in expectation to the least-squares solution: its error bound decays nearly exponentially, as for standard RK, before transitioning to an $\mathcal{O}(1/k)$ rate. Numerical experiments illustrate the results.
\end{abstract}
 
\maketitle

\section{Introduction and Main Results} \label{sec:intro}
 
    \subsection{Introduction}
    
    Given a matrix $\vec A \in \mathbb{R}^{m\times n}$ of full column rank, with $m \geq n \geq 2$, and some $\vec b\in \RR^m$, consider the overdetermined system $\vec A\vec x = \vec b$. When $\vec b\notin\range(\vec A)$, as happens in many practical applications in science and computing, we often wish to find the least-squares solution
    \begin{equation}\label{eq:def_least_squares}
        \vec x^* := \argmin_{\vec x\in \RR^n}\|\vec b - \vec A\vec x\|_2^2.
    \end{equation}
    Least-squares problems appear frequently in scientific computing and information processing~\cite{hansen2013least, scott2025sparse, nievergelt2000tutorial, lines1984review}, and efficient approximation of least-squares solutions is of significant interest. 
    
    For very tall systems, such as when the number of rows is massive (e.g., $m \approx 10^{12}$), it may be impossible to store even a single column of $\vec A$ within the random-access memory of available computing resources. In this case, we may desire a \textit{row-access} algorithm, in which only a single row of $\vec A$ is needed at any particular step of the calculation. Compare this to column-access methods, such as Gauss--Seidel and its variations, which have access to entire columns of $\vec A$ during execution. Column-access methods are suitable when computer memory is not a limiting factor, and they may achieve exponential convergence to least-squares solutions for inconsistent systems~\cite{leventhal2010randomized, bai2019greedy, lok2026subspace, hefny2017rows}. However, in the streaming setting, where each step uses one freshly sampled row and no full passes over the data are made, row-access methods cannot in general converge exponentially to the least-squares solution of an inconsistent system, and the best attainable rate is $\mathcal O(1/k)$ as the iteration count $k$ tends to infinity~\cite{rakhlin2011making, jain2018parallelizing, TARK2025}.

    We consider the relaxed Kaczmarz algorithm, defined as follows: 
    given an arbitrary initial guess $\vec x_0$, define $\vec x_{k+1}$ recursively for $k=0, 1, \ldots$ by the update rule
    \begin{equation}\label{eq:updaterule}
    \vec x_{k+1} = \vec x_k + \alpha_k\frac{b_{i_k} - \aik^\top \vec x_k}{\|\aik\|_2^2} \aik,
    \end{equation}
    where $\alpha_k$ is a relaxation parameter (also called the learning rate), $\vec a_i^\top$ denotes the $i$-th row of $\vec A$, and $i_k$ is chosen from $\{1, 2, \ldots, m\}$. We write $(\alpha_k)_{k=0}^\infty$ to denote the full learning rate schedule. If, for a particular step $k$, we choose $\alpha_k = 1$, then $\vec x_{k+1}$ satisfies the $i_k$-th row of the system,
    \[
    \vec a_{i_k}^\top \vec x_{k + 1} = b_{i_k} 
    \]
    by construction. 
    
    The unrelaxed ($\alpha_k = 1$) update projects the current iterate $\vec x_{k}$ orthogonally onto the $(n-1)$-dimensional affine hyperplane $V_{i_k}$, where
    \[
    V_i = \{\vec x\in \RR^n \mid \vec a_i^\top \vec x = b_i\}.
    \]
    The relaxation parameter $\alpha_k$ controls this step: $\alpha_k = 1$ gives a full step orthogonally onto $V_{i_k}$, $\alpha_k = 1/2$ moves $\vec x_k$ halfway to $V_{i_k}$, and $\alpha_k = 2$ reflects $\vec x_k$ across $V_{i_k}$.

    \subsection{Background} \label{sec:background}
 
    The Kaczmarz algorithm, first proposed in Kaczmarz's 1937 paper~\cite{kaczmarz}, is \eqref{eq:updaterule} with $\alpha_k \equiv 1$ and cyclic (rather than random) row selection, $i_k = (k \bmod m) + 1$. Kaczmarz's initial analysis was limited to square, consistent systems, although the method can be applied to overdetermined consistent systems as well. Variations of the algorithm have been developed and have addressed two shortcomings of the original: convergence is guaranteed only when $\vec A \vec x = \vec b$ is a consistent system, and an adversarial ordering of the rows could force extremely slow convergence~\cite{feichtinger1992, natterer2001}.
 
     Strohmer and Vershynin addressed the row-ordering issue by selecting rows of $\vec A$ in proportion to their squared Euclidean norms, thereby removing the dependence on row order in their analysis and creating the Randomized Kaczmarz (RK) algorithm~\cite{vershynin2009}, a special case of \eqref{eq:updaterule} taking $\alpha_k \equiv 1$ and $i_k$ chosen randomly proportionally to their Euclidean norm. However, their analysis and error bound apply only to consistent systems. In the case of an inconsistent system $\vec A\vec x = \vec b$, the RK iterates do not converge to $\vec x^*$ but fluctuate at a nonzero error level, the convergence horizon, which is bounded above as follows: 
    \begin{theorem}[RK convergence horizon~\cite{zouzias2013randomized}]\label{thm:RK_convergence_window}
    Let $\vec A\in \mathbb{R}^{m\times n}$ have full column rank and let $\vec b \in\mathbb R^m$ be arbitrary. Select some initial guess $\vec x_0\in \mathbb R^n$. Then, the expected squared error of the RK iterates satisfies the bound
    \[
    \EE \|\vec x_k - \vec x^*\|_2^2 \leq (1 - \kappa(\vec A)^{-2})^k \|\vec x_0 - \vec x^*\|_2^2 + \|\vec A^{\dagger}\|_2^2 \|
    \vec b - \vec A\vec x^*\|_2^2.
    \]
    \end{theorem}
    Here $\vec A^{\dagger}$ denotes the left inverse of $\vec A$, so that $\|\vec A^{\dagger}\|_2 = 1/\sigma_n$, where $\sigma_n$ is the smallest singular value of $\vec A$, and $\kappa(\vec A) = \|\vec A\|_F/\sigma_n$ is the Demmel condition number (see Section~\ref{sec:preliminaries}). When the given system is consistent, $\|\vec b - \vec A\vec x^*\|_2^2 = 0$, and the upper bound given by Theorem~\ref{thm:RK_convergence_window} reduces to purely exponential decay.

    \subsection{Related Work} \label{sec:related}
 
    Variations of the Kaczmarz algorithm have been considered by a great many authors~\cite{cai2012exponential, eldar2011acceleration, haddock2022quantile, liu2016accelerated, necoara2019faster, needell2010}. One variant for solving least squares, Randomized Extended Kaczmarz (REK) of Zouzias and Freris~\cite{zouzias2013randomized}, is a hybrid row-column-access method which, at each iteration, samples a column of $\vec A$ and projects an auxiliary vector $\vec z^{(k)}$ onto the orthogonal complement of that column so that $\vec z^{(k)}$ converges to the component of $\vec b$ orthogonal to the column space of $\vec A$, then samples a row of $\vec A$ and applies a classical Kaczmarz step (i.e., \eqref{eq:updaterule} with $\alpha_k = 1$) to the consistent system $\vec A\vec x = \vec b - \vec z^{(k)}$. REK converges exponentially to the least-squares solution $\vec x^*$ in expectation at the rate $(1 - \kappa(\vec A)^{-2})^{\lfloor k/2\rfloor}$. Needell, Zhao, and Zouzias~\cite{needell2015randomized} later built upon REK with a blockwise variation, which first partitions $\vec A$ into row and column partitions and selects them uniformly at random, sampling one column block and one row block for each iteration. These blocks then replace the individual rows and columns used in REK, and the resulting method likewise converges exponentially. However, neither method is suitable for extremely overdetermined systems in which storing a column of $\vec A$ is beyond available computer memory; it is precisely this column access that allows for the exponential convergence which purely row-access methods cannot achieve.

   Given a burn-in period $t_b$ and final time $t$, Tail-Averaged Randomized Kaczmarz (TARK)~\cite{TARK2025} estimates $\vec x^*$ by 
    \begin{equation}\label{eq:tail_average_definition}
        \vec x^* \approx \overline{\vec x}_t = \frac{1}{t - t_b} \sum_{k=t_b}^{t-1} \vec x_k,
    \end{equation}
    where $\vec x_0, \ldots, \vec x_{t-1}$ are standard (unrelaxed) RK iterates and only the tail, from index $t_b$ onward, is averaged. The authors of TARK show that its expected squared error is bounded above by the sum of an exponentially decaying term and one which decays like $1/t$ as the stopping time $t \to\infty$~\cite{TARK2025}; for a fixed burn-in period $t_b$, the expected squared error of TARK vanishes at rate 
    \[
    \frac{2\kappa(\vec A)^2 - 1}{t}\|\vec A^{\dagger}\|_2^2 \|\vec b - \vec A\vec x^*\|_2^2\qquad \text{as } t\to\infty.
    \]
    
    In this paper, we consider an approach based only on learning rate manipulation, inspired by Marshall and Mickelin~\cite{Marshall2023}, who study a tall consistent system $\vec A\vec x = \vec b$ observed only through a corrupted right-hand side $\tilde{\vec b}$, whose entries carry independent mean-$0$ noise with variance proportional to the squared norm of the corresponding row of $\vec A$. For this noise model they derive a learning rate schedule that breaks through the convergence horizon. In the least-squares setting, the role of the noise is played by the least-squares residual, which need not be random, and the cross term it contributes vanishes exactly and deterministically, for every iterate, because of norm-squared sampling and the normal equations (Remark~\ref{rmk:cancellation}). 
    
    We derive a scheduled learning rate $(\alpha_k)_{k=0}^{\infty}$ which, at each step of the computation, minimizes an upper bound on the expected approximation error. We show that the resulting variant of the relaxed RK algorithm with our prescribed learning rate, which we call Bound-Optimized Randomized Kaczmarz (BORK), converges to the least-squares solution $\vec x^*$ in expectation. 
 
    \subsection{Summary of Main Contributions}
    Supposing $\vec A\vec x = \vec b$ is an inconsistent linear system, we study the problem of approximating the least-squares solution $\vec x^*$, as defined in \eqref{eq:def_least_squares}, using BORK. We have the following results: 
    \begin{itemize}
        \item We derive the learning rate which, at each step, minimizes an upper bound on the expected error. 
        \item The schedule depends on two user-provided parameters: $\kappa$, an upper bound on the condition number $\kappa(\vec A)$ that sets how quickly the learning rate decays, and $\gamma_0$, an upper bound on the scaled initial error $\gamma^*$ that sets how long the learning rate stays close to $1$.
        \item When $\gamma_0$ is large compared with $\kappa^2$, the error bound decays at essentially the exponential rate $(1-\kappa^{-2})^k$ of standard RK for roughly the first $(\kappa^2-1)\ln(\gamma_0/\kappa^2)$ iterations. 
        \item We show that the bound on the expected squared error decays like $\kappa^4\lambda^2/k$ as $k\to\infty$, where $\lambda^2$ is the scaled least-squares residual \eqref{eq:lambda_def}. In the streaming regime $k \ll m$, where rows are effectively never revisited, this is the best possible rate for methods that use one sampled row per step~\cite{nemirovskij1983problem}; methods that make repeated passes over a finite system can converge exponentially (see the discussion of finite-sum methods in~\cite{agarwal2015lower}).
        \item As the noise in the system vanishes, the optimized learning rate approaches $1$ nonuniformly, with a transition point that recedes to infinity logarithmically in the noise. That is, the Randomized Kaczmarz algorithm analyzed by Strohmer and Vershynin~\cite{vershynin2009} is recovered, pointwise in $k$, as a limiting case of our method. 
    \end{itemize}
 
    \subsection{Preliminaries} \label{sec:preliminaries}
    Here we fix the notation and standing assumptions for the rest of the paper. We write $f(k) = \mathcal O(g(k))$ to mean there exist constants $M \in \RR_{>0}$ and $K\in\NN$ such that 
    \begin{equation}\label{eq:big_o_definition}
    |f(k)| \leq M |g(k)| \quad \text{for all } k\geq K.
    \end{equation}
    The explicit arguments of the functions are not necessary and may be omitted for brevity.
    In the context of our analysis, the constants $M$ and $K$ may depend on the parameters of the algorithm being analyzed, but they do not depend on the step count $k$.
 
    For asymptotic equivalence, we write $f(k)\sim g(k)$ to mean that the ratio $f/g$ approaches $1$, 
    \[
    \lim_{k\to\infty} \frac{f(k)}{g(k)} = 1.
    \]
 
    Let $\vec A\in \mathbb R^{m\times n}$ have full column rank, with $m\geq n \geq 2$; let $\vec b\in \mathbb R^m$ be any vector not in the range of $\vec A$. 
    Let $\vec x_0\in \RR^n$ be an arbitrary initial guess of $\vec x^*$, and let $\kappa(\vec A) = \|\vec A\|_F / \sigma_n$ denote the Demmel condition number of $\vec A$, where $\sigma_n > 0$ is the matrix's smallest singular value. 
    Let $\kappa > 1$ and $\gamma_0 > 0$ be user-provided parameters. Since $\|\vec A\|_F^2 = \sum_{i=1}^n \sigma_i^2 \geq n\sigma_n^2$, we have $\kappa(\vec A) \geq \sqrt{n} \geq \sqrt{2}$, so the requirement $\kappa > 1$ holds automatically whenever $\kappa \geq \kappa(\vec A)$.
    \subsection{Main Results} \label{sec:results_and_discussion}
 
    In this section, we state and discuss our main result and its associated corollaries. Proofs of our results are given in Section~\ref{sec:allproofs}, in order of appearance.
 
    Under the assumptions of Section~\ref{sec:preliminaries}, Algorithm~\ref{alg:BORK} describes a pseudocode implementation of Bound-Optimized Randomized Kaczmarz (BORK). 
 
\begin{algorithm}[htbp]
    \caption{Bound-Optimized Randomized Kaczmarz (BORK)}\label{alg:BORK}
        \begin{algorithmic}[1]
        \Require{Matrix $\vec A \in \mathbb{R}^{m \times n}$, vector $\vec b \in \mathbb{R}^m$, initial guess $\vec x_0\in \mathbb R^n$, parameters $\kappa$, $\gamma_0$}
 
        \For{$k=0, 1, 2, \ldots$}
            \State $\alpha_k \gets \frac{\kappa^{-2} \gamma_k}{\kappa^{-2}\gamma_k +  1}$ 
            \State Pick index $i_k \in \{1, \dots, m\}$ with probability $\mathbb P(i_k = j) = \|\vec a_{j}\|_2^2 / \|\vec A\|_F^2$
            \State $\vec x_{k+1} \gets \vec x_k + \alpha_k \frac{b_{i_k} - \aik^\top \vec x_k}{\|\aik \|_2^2} \aik$
            \State $\gamma_{k+1} \gets \gamma_k(1 - \kappa^{-2}\alpha_k)$
        \EndFor
    \end{algorithmic}
\end{algorithm}
 
    \subsubsection{Main Result}
    
    The following statement of our main result bounds the expected squared error of BORK as a function of the step count $k$.
 
    \begin{theorem}\label{thm:mainresult} 
    Under the assumptions and notation of Section~\ref{sec:preliminaries}, choosing 
    \[
    \kappa \geq  \kappa(\vec A) \quad \text{and}\quad \gamma_0 \geq \gamma^* := \frac{\|\vec x_0 - \vec x^*\|_2^2 \|\vec A\|_F^2}{\|\vec b - \vec A\vec x^*\|_2^2}
    \]
    in Algorithm~\ref{alg:BORK}, the expected squared error of the $k$-th iterate satisfies
    \[
    \EE \|\vec x_k - \vec x^*\|_2^2 \leq \gamma_k \frac{\|\vec b - \vec A \vec x^*\|_2^2}{\|\vec A\|_F^2}.
    \]
    In the special case $\gamma_0 = \gamma^*$, 
    \[
    \EE \|\vec x_k - \vec x^*\|_2^2 \leq \left(\frac{\gamma_k}{\gamma_0}\right)  \|\vec x_0 - \vec x^*\|_2^2.
    \]
    \end{theorem}
    The proof of Theorem~\ref{thm:mainresult} is given in Section~\ref{sec:mainproof}.
    We discuss the limiting case of a noiseless system later, in Corollary~\ref{cor:alphaasymp}. 
 
    \subsubsection{Behavior of $\gamma_k$}
    
    It may not be immediately clear from the statement of Theorem~\ref{thm:mainresult} how we expect $\EE\|\vec x_k - \vec x^*\|_2^2$ to decay. In fact, the sequence $(\gamma_k)$ exhibits two distinct decay regimes: nearly exponential in the short-time regime, and algebraic with rate $1/k$ in the long-time regime. 
 
    \begin{corollary}[Convergence behavior of $\gamma_k$]\label{lem:gammaconvergence}
    For any choice of parameters $\gamma_0 > 0$ and $\kappa > 1$, the resulting sequence $(\gamma_k)_{k=0}^{\infty}$ is positive, strictly decreasing, and converges to $0$ as $k\to \infty$.
    \end{corollary}

    \begin{corollary}[Short-time regime of $\gamma_k$]\label{cor:gammashort}
        For any $\gamma_0 > 0$, $\kappa > 1$ and tolerance $\epsilon > 0$, and any $k$ satisfying 
        \[
        0\leq k \leq  (\kappa^2 - 1) \ln\left( \frac{\epsilon\gamma_0}{\kappa^2} \right),
        \]
        the resulting sequence of terms $\gamma_k$ satisfies the bound 
        \[
        (1 - \kappa^{-2})^k \gamma_0 \leq \gamma_k \leq (1 + \epsilon) (1 - \kappa^{-2})^k \gamma_0.
        \]
    \end{corollary}
 
    That is, under the assumptions stated in Corollary~\ref{cor:gammashort}, the sequence $(\gamma_k)$ decays nearly exponentially; it stays within a factor of $(1 + \epsilon)$ of the purely exponentially decaying sequence $((1 - \kappa^{-2})^k \gamma_0)$. If the provided parameter $\gamma_0$ is small enough that, for the selected tolerance $\epsilon > 0$, $\gamma_0 < \kappa^2/\epsilon$,
    then the upper bound for $k$ stated in Corollary~\ref{cor:gammashort} is less than 0, and no period of nearly exponential decay occurs for the selected tolerance $\epsilon$.
 
    \begin{corollary}[Long-time regime of $\gamma_k$]\label{cor:gammalong}
        For any choice of parameters $\gamma_0 > 0$ and $\kappa > 1$, the sequence $(\gamma_k)$ converges to $0$, and 
        \[
        \gamma_k \sim \frac{\kappa^4}{k},
        \]
        as $k\to\infty$.
    \end{corollary}
 
    Corollary~\ref{cor:gammalong} reveals the long-time behavior of $\gamma_k$ as $k\to\infty$, showing that it decays as $\mathcal O(1/k)$. TARK likewise achieves asymptotic $\mathcal O(1/k)$ decay, so comparing the two methods' upper bounds reduces to comparing their leading coefficients, which we will discuss in Section~\ref{sec:tark_comparison}.
    
    Although the sequence $\gamma_k$ converges to $0$, the asymptotic factor $\kappa^4$ is of practical significance: over-estimating $\kappa(\vec A)$ by $10\%$ (that is, taking $\kappa = 1.1\,\kappa(\vec A)$) inflates $\kappa^4$ by about $46\%$. A discussion of the effects of estimation errors in $\kappa$ and $\gamma_0$ is given in Section~\ref{sec:parameter_estimation}.

    \subsubsection{Behavior of $\alpha_k$}
 
    The explicit behavior of the optimized learning rate schedule $(\alpha_k)_{k=0}^{\infty}$ is of interest to us. Since the sequence $(\alpha_k)_{k=0}^{\infty}$ is given entrywise as a function of $\gamma_k$, understanding the asymptotic behavior of $\gamma_k$ reveals that of $\alpha_k$ as well. For the error to converge to $0$ in expectation, it is both necessary and sufficient that $\alpha_k \to 0$ and $\sum \alpha_k = \infty$ (see~\cite[Theorem~3]{lin2015learning}). Our optimized $\alpha_k$ satisfies both conditions.
    
    \begin{corollary}[Learning rate vanishes and has infinite mass]\label{cor:alpha_asymptotics}
        For any choice of $\gamma_0 > 0$ and $\kappa > 1$, the resulting optimized learning rate schedule $(\alpha_k)_{k=0}^{\infty}$ as in Algorithm~\ref{alg:BORK} converges to $0$ and $\sum_{k=0}^\infty \alpha_k = \infty$. 
    \end{corollary}
 
    Similarly, one might ask how the noise in the system, $\vec b - \vec A\vec x^*$, affects $\alpha_k$. As the noise decreases and $\vec A\vec x = \vec b$ approaches a consistent system, one expects the learning rate to approach the constant $\alpha_k \equiv 1$ of standard RK~\cite{vershynin2009}, which minimizes the one-step bound \eqref{eq:tomin} when $\vec b - \vec A\vec x^* = \vec 0$.
    
    \begin{corollary}[Learning rate approaches $1$ as noise vanishes]\label{cor:alphaasymp}
        Let $\vec A\in \RR^{m\times n}$ have full column rank with $m \geq n \geq 2$, let $\vec b\in \range(\vec A)$, and let $\hat{\vec x}$ be the unique solution of $\vec A\vec x = \vec b$. Fix $\kappa > 1$ and an initial guess $\vec x_0 \neq \hat{\vec x}$. For $\vec\epsilon\in\RR^m$ whose component orthogonal to $\range(\vec A)$ is nonzero, let $\vec x^*_{\vec\epsilon}$ be the least-squares solution of $\vec A\vec x = \vec b + \vec\epsilon$, and let $(\alpha_k)$ be the schedule of Algorithm~\ref{alg:BORK} for this system with 
        \[
        \gamma_0 = \gamma^*_{\vec\epsilon} := \frac{\|\vec x_0 - \vec x^*_{\vec\epsilon}\|_2^2\|\vec A\|_F^2}{\|(\vec b+\vec\epsilon) - \vec A\vec x^*_{\vec\epsilon}\|_2^2}.
        \] 
        Then, for each fixed $K \geq 0$, $\alpha_K \to 1$ as $\|\vec\epsilon\|_2 \to 0$.
    \end{corollary}

    Corollary~\ref{cor:alphaasymp} links BORK and the standard Randomized Kaczmarz algorithm. Indeed, the corollary says the standard Randomized Kaczmarz algorithm is recovered as a limiting case of BORK by considering, for some fixed $\vec A$ and $\vec b$, the behavior of the BORK rate
    \[
    \alpha_k := \frac{\gamma_k\kappa^{-2}}{\gamma_k \kappa^{-2} + 1},
    \]
    as the noise in the system tends to $\vec 0$. As the noise decreases, the sequence $(\alpha_k)$ starts closer to $1$ and stays close to it for more iterations. 
 
    The convergence in Corollary~\ref{cor:alphaasymp} is pointwise in $K$ but not uniform, and the point at which $\alpha_k$ leaves a neighborhood of $1$ recedes only logarithmically as the noise vanishes. For each fixed $\vec\epsilon$, $\alpha_k \to 0$ as $k\to\infty$ by Corollary~\ref{cor:alpha_asymptotics}, so $\sup_k |1 - \alpha_k| = 1$ for every $\vec\epsilon$. For the transition point, write $c := 1 - \kappa^{-2}$. By Corollary~\ref{cor:gammashort} and \eqref{eq:envelope}, $c^k\gamma_0 \leq \gamma_k \leq c^k\gamma_0 + \kappa^2$, and $\alpha = \gamma/(\gamma+\kappa^2)$ is increasing in $\gamma$, so
    \[
    1 - \frac{\kappa^2}{c^k\gamma_0} \;\leq\; \alpha_k \;\leq\; \frac{c^k\gamma_0 + \kappa^2}{c^k\gamma_0 + 2\kappa^2}.
    \]
    Hence $\alpha_k \geq 1 - \delta$ for $k \leq (\kappa^2-1)\ln(\delta\gamma_0/\kappa^2)$, and $\alpha_k \leq 2/3$ for $k \geq \kappa^2\ln(\gamma_0/\kappa^2)$. The transition index is therefore of order $\kappa^2\ln\gamma_0$. With $\gamma_0 = \gamma^*_{\vec\epsilon}$, whose numerator tends to a positive constant as the noise vanishes (see the proof of Corollary~\ref{cor:alphaasymp}), the transition index grows like $\kappa^2\ln\left(1/\|(\vec b + \vec\epsilon) - \vec A\vec x^*_{\vec\epsilon}\|_2^2\right)$, that is, only logarithmically in the inverse of the least-squares residual.
 
\begin{figure}[!htbp]
        \centering
        \includegraphics[width=0.8\textwidth]{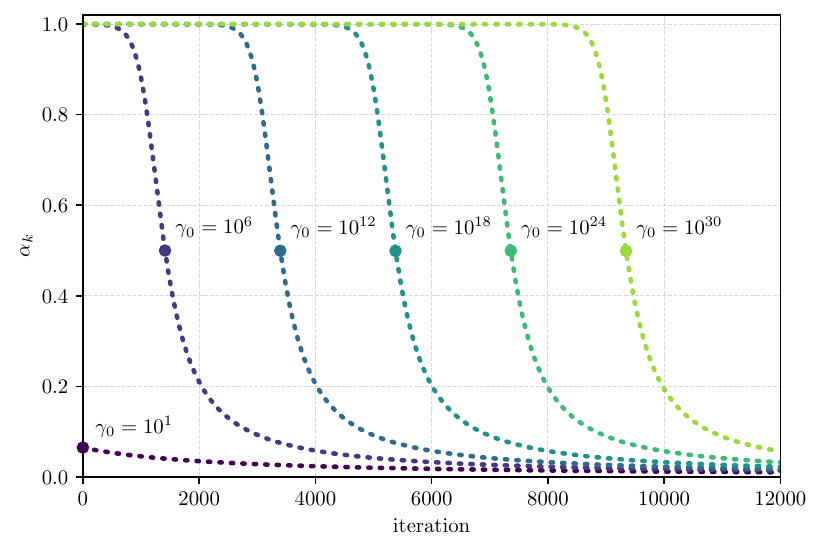}
        \caption{The behavior of $\alpha_k$ for different values of $\gamma_0$ across several orders of magnitude, with $\kappa = 12$. Each dot marks the first iteration at which $\alpha_k < 1/2$.}
        \label{fig:alpha_vs_gamma}
    \end{figure}

    The behavior of $\alpha_k$ as $\gamma_0$ tends towards infinity is depicted in Figure~\ref{fig:alpha_vs_gamma}. With a fixed $\kappa = 12$, we plot the sequence $(\alpha_{k})$ for several values of $\gamma_0$ between $\gamma_0 = 10$ and $\gamma_0 = 10^{30}$. 
 
   Notable in the plot is the similar shape for each plotted curve, differing only by translation to the right in proportion to the logarithm of $\gamma_0$. We may build some intuition for the observed behavior by invoking the behavior regimes of $\gamma_k$ established by Corollaries~\ref{cor:gammashort} and \ref{cor:gammalong}, and recalling the definition of $\alpha_k$ for some given pair of $\gamma_0$ and $\kappa$, 
    \[
    \alpha_k = \frac{\kappa^{-2}\gamma_k}{\kappa^{-2}\gamma_k + 1}.
    \]
    When $\gamma_k$ is large, $\alpha_k\approx 1$, and the algorithm behaves like standard RK, achieving nearly exponential decay. By Corollary~\ref{cor:gammashort}, $\gamma_k$ stays within a factor $1+\epsilon$ of $(1-\kappa^{-2})^k\gamma_0$ for $k \leq (\kappa^2-1)\ln(\epsilon\gamma_0/\kappa^2)$, so $\alpha_k$ remains close to $1$ for about that many iterations, and each tenfold increase in $\gamma_0$ delays the transition by between $(\kappa^2-1)\ln 10$ and $\kappa^2\ln 10$ iterations. For $\kappa = 12$ this is about $330$ iterations per decade, or roughly $1980$ iterations between consecutive curves in Figure~\ref{fig:alpha_vs_gamma}, whose values of $\gamma_0$ differ by factors of $10^6$. 
 
    \subsubsection{Comparison against TARK}\label{sec:tark_comparison}
    Here we compare our method against TARK of Epperly, Goldshlager, and Webber~\cite{TARK2025}. We show that manipulation of the learning rate schedule alone is enough to guarantee convergence to the least-squares solution $\vec x^*$ with no need for tail averaging. Since both bounds decay as $\mathcal O(1/k)$, we must instead compare the coefficients hidden in the asymptotic notation. Define the shorthand 
    \begin{equation}\label{eq:lambda_def}
    \lambda^2 := \frac{\|\vec b - \vec A\vec x^*\|_2^2}{\|\vec A\|_F^2}. 
    \end{equation}
    Given an error bound $B(k)$ for the $k$-th iterate of an algorithm, if 
    \[
    L = \lim_{k\to\infty} k B(k) 
    \]
    exists, we call $L$ the \textit{leading coefficient} of $B(k)$. For example, the leading coefficient of BORK's bound is 
    \begin{equation}\label{eq:bork_leading_coefficient}
    L_B = \kappa^4 \lambda^2,
    \end{equation}
    which follows from Corollary~\ref{cor:gammalong}, since the upper bound in Theorem~\ref{thm:mainresult} equals $\gamma_k \lambda^2$.
 
    We begin by restating two theorems regarding the error of TARK. In the following discussion, we set $\kappa = \kappa(\vec A)$ and consider the idealized case in which $\kappa(\vec A)$ is known exactly. 
    
    \begin{theorem}[Mean square error bound for TARK~\cite{TARK2025}]\label{thm:tark_thm_2}
        For any initial guess $\vec x_0$, the TARK estimator satisfies 
        \begin{equation}\label{eq:tark_thm_2}
            \EE \| \overline{\vec x}_t - \vec x^*\|_2^2 \leq (1 - \kappa^{-2})^{t_b} \|\vec x_0 - \vec x^*\|_2^2 + \frac{2\kappa^2 - 1}{t - t_b}\|\vec A^{\dagger}\|_2^2 \|\vec b - \vec A\vec x^*\|_2^2.
        \end{equation}
    \end{theorem}
    \begin{theorem}[Alternative TARK error bound~\cite{TARK2025}]\label{thm:tark_thm_3}
        For any initial guess $\vec x_0$ and fixed $t_b$, the TARK estimator satisfies 
        \begin{equation}\label{eq:tark_thm_3}
        \EE \| \overline{\vec x}_t - \vec x^*\|_2^2 \leq \frac{2\kappa^2 - 1}{t - t_b}\left(\frac{\kappa^2(1 - \kappa^{-2})^{t_b}}{t - t_b}\|\vec x_0 - \vec x^*\|_2^2 + \|\vec A^{\dagger}\|_2^2 \|\vec b - \vec A\vec x^*\|_2^2\right).
    \end{equation}
    \end{theorem}
    Theorem~\ref{thm:tark_thm_2} guarantees that TARK converges as $t_b \to \infty$ and $t - t_b\to\infty$, and Theorem~\ref{thm:tark_thm_3} guarantees convergence when $t_b$ is fixed and only $t\to\infty$.
    Substituting \eqref{eq:lambda_def} into the bound given by Theorem~\ref{thm:tark_thm_3}, the upper bound \eqref{eq:tark_thm_3} now reads 
    \begin{equation}\label{eq:tark_thm_3_alt}
        \EE \| \overline{\vec x}_t - \vec x^*\|_2^2 \leq \frac{2\kappa^2 - 1}{t - t_b}\left(\frac{\kappa^2(1 - \kappa^{-2})^{t_b}}{t - t_b}\|\vec x_0 - \vec x^*\|_2^2 + \kappa^2 \lambda^2\right).
    \end{equation}
    Fix a burn-in period $t_b$ and denote by $B_T(t)$ the right-hand side of \eqref{eq:tark_thm_3_alt}. Then, 
    \[
    t B_T(t) = \frac{t(2\kappa^2 - 1)}{t-t_b}\left(\frac{\kappa^2(1 - \kappa^{-2})^{t_b}}{t - t_b}\|\vec x_0 - \vec x^*\|_2^2 + \kappa^2 \lambda^2\right).
    \]
    As $t\to\infty$, the factor $t/(t - t_b)$ approaches $1$, and the first parenthesized term vanishes since $t_b$ is constant. It follows that 
    \begin{equation}\label{eq:tark_coefficient}
    L_T = \lim_{t\to\infty} t B_T(t) = (2\kappa^2 - 1) \kappa^2 \lambda^2
    \end{equation}
    is the leading coefficient of TARK's error bound in the fixed-burn-in-period case. We claim that no choice of burn-in period $t_b$, even one which grows with $t$, improves upon \eqref{eq:tark_coefficient}. Let $0\leq t_b < t$. Since
    \[
    (1 - \kappa^{-2})^{t_b} \|\vec x_0 - \vec x^*\|_2^2 \geq 0
    \]
    in Theorem~\ref{thm:tark_thm_2} and 
    \[
    \frac{\kappa^2(1 - \kappa^{-2})^{t_b}}{t - t_b}\|\vec x_0 - \vec x^*\|_2^2 \geq  0
    \]
    in Theorem~\ref{thm:tark_thm_3}, the right-hand side of each theorem is at least 
    \[
    \frac{(2\kappa^2 - 1)\kappa^2\lambda^2}{t - t_b} \geq \frac{L_T}{t}.
    \]
    That is, regardless of the total number of iterations $t$ and burn-in period $0\leq t_b < t$, the right-hand sides of Theorems~\ref{thm:tark_thm_2} and \ref{thm:tark_thm_3} are at least $L_T / t$. 
 
\begin{figure}[!htbp]
    \centering
    \includegraphics[width=0.8\textwidth]{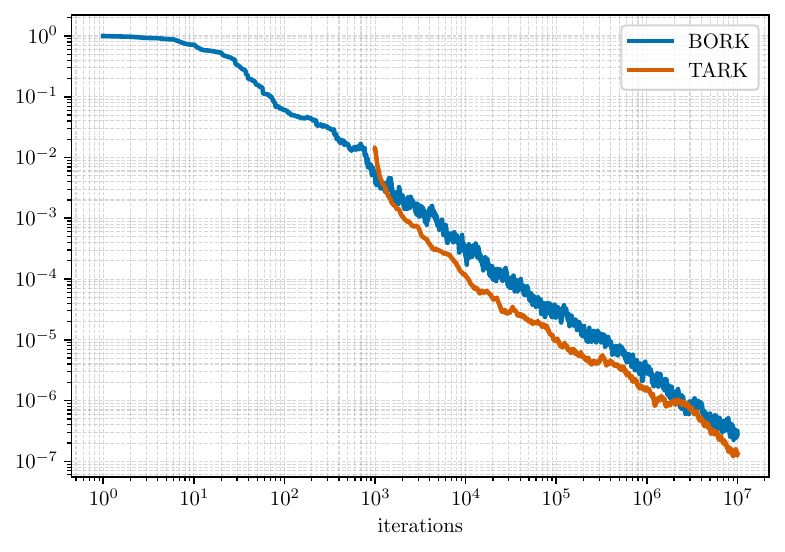}
    \caption{Relative error of TARK vs.\ BORK on Polynomial Least-Squares Fitting.}
    \label{fig:polyplot}
\end{figure}

    We can now compare the leading coefficients $L_B$ and $L_T$ of BORK and TARK, respectively. We consider the ratio 
    \[
    \frac{L_T}{L_B} = \frac{(2\kappa^2 - 1)\kappa^2\lambda^2}{\kappa^4\lambda^2} = 2 - \kappa^{-2},
    \]
    which is strictly greater than $1$ since $\kappa > 1$. This shows $L_T > L_B$ regardless of $\vec A$ for a fixed $t_b$. But by the previous paragraph, the same lower bound $L_T / t$ still holds for an arbitrary burn-in period $t_b$, including the case that $t_b$ is allowed to grow with $t$. That is, when $\kappa = \kappa(\vec A)$, the bound for BORK has the smaller leading coefficient for every choice of burn-in period. This comparison concerns upper bounds rather than errors (compare Figures~\ref{fig:polyplot} and \ref{fig:fourier_BORK_vs_TARK}), and since $L_B = \kappa^4\lambda^2$ in general, the advantage holds only if $(\kappa/\kappa(\vec A))^4 < 2 - \kappa(\vec A)^{-2}$, that is, unless $\kappa(\vec A)$ is over-estimated by more than roughly $11$--$19\%$.

\section{Experiments} \label{sec:experiments}
In this section we present numerical experiments that illustrate the theoretical results and compare BORK with other Kaczmarz-type methods from the literature. All code used in these experiments is available on GitHub at
 \begin{center}\url{https://github.com/wyattwhiting/BORK}\end{center}
 
\subsection{Simple Example}\label{sec:simple}
 
\begin{figure}[!htbp]
    \centering
    \includegraphics[width=0.8\textwidth]{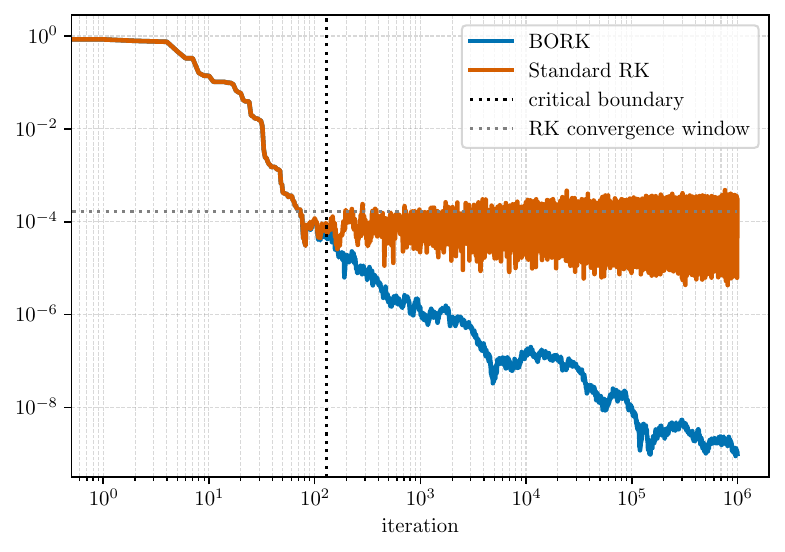}
    \caption{Relative error of BORK and standard Randomized Kaczmarz ($\alpha_k \equiv 1$) by iteration count, with the RK convergence horizon $R^2/\|\vec x^*\|_2^2$ from \eqref{eq:RK_convergence_window} and the near-exponential boundary \eqref{eq:critical_boundary} indicated.}
    \label{fig:bork_v_rk}
\end{figure}

Let $m = 200$, $n = 10$, and select $\vec A\in \mathbb R^{m\times n}$ and $\hat{\vec x}\in \mathbb R^n$ each with i.i.d.\ standard normal entries $a_{ij}$ and $\hat x_i$, respectively. Create $\vec b = \vec A \hat{\vec x} + \vec\epsilon$, where $\vec{\epsilon}$ has i.i.d.\ normal entries with mean $0$ and variance $10^{-3}$. After sampling an instance of $\vec A$ and $\vec b$, we compare the relative error 
\[
\err_{\text{rel}}(k) = \frac{\|\vec x_k - \vec x^*\|_2^2}{\|\vec x^*\|_2^2}
\]
of BORK and the standard Randomized Kaczmarz method~\cite{vershynin2009}. Both methods start from $\vec x_0 = \vec 0$, and BORK uses the parameters of Theorem~\ref{thm:mainresult} computed exactly, $\kappa = \kappa(\vec A)$ and $\gamma_0 = \gamma^*$, which is possible here because $\vec x^*$ and $\sigma_n$ are cheap to compute for a matrix of this size. To ensure that any differences between the two algorithms are caused only by the learning rate, we force BORK and standard Randomized Kaczmarz to access rows in the same random order. We allow each algorithm to perform $N=10^6$ iterations and plot the relative error at each step $k$. Figure~\ref{fig:bork_v_rk} illustrates the results of Corollary~\ref{cor:gammashort}, selecting tolerance $\epsilon = 1/2$, and indicating the critical boundary 
\begin{equation}\label{eq:critical_boundary}
    K_\epsilon = (\kappa^2 - 1)\ln\left(\frac{\epsilon \gamma_0}{\kappa^2}\right)
\end{equation}
with a vertical dotted line. A horizontal dotted line indicates the convergence horizon for RK given by Theorem~\ref{thm:RK_convergence_window}, drawn on the same relative scale as $R^2/\|\vec x^*\|_2^2$, where
\begin{equation}\label{eq:RK_convergence_window}
R^2 = \|\vec A^{\dagger}\|_2^2 \|\vec b - \vec A\vec x^*\|_2^2.
\end{equation}
 
 As depicted in Figure~\ref{fig:bork_v_rk}, the relative errors of the two methods are visually indistinguishable until iteration $K_\epsilon$ defined by \eqref{eq:critical_boundary} is reached. Beyond this point, BORK enters the asymptotic $1/k$ regime predicted by Corollary~\ref{cor:gammalong}, and unrelaxed RK makes no consistent progress beyond its horizon. 
 
\begin{figure}[!htbp]
    \centering
    \includegraphics[width=0.8\textwidth]{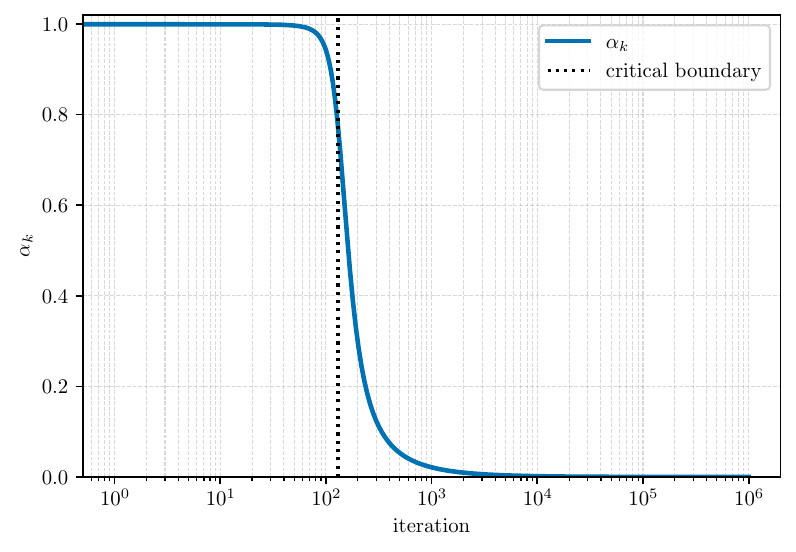}
    \caption{The learning rate $\alpha_k$ with the computed critical boundary $K_\epsilon$.}
    \label{fig:bork_v_rk_alphas}
\end{figure}

For the same experimental setup, random sample of $\vec A$ and $\vec b$, and horizontal axis scaling as used in Figure~\ref{fig:bork_v_rk}, Figure~\ref{fig:bork_v_rk_alphas} depicts the learning rate $\alpha_k$. The dotted vertical line again indicates the critical boundary $k=K_\epsilon$ computed by \eqref{eq:critical_boundary}. We observe that $\alpha_k$ falls precipitously away from $1$ beyond the critical boundary $K_\epsilon$. 
 
\subsection{Polynomial Least-Squares Fitting} \label{sec:exp2}
 
In this task, the goal is to find a best-fit polynomial of degree $d-1$, with $d = 25$, to noisy samples of a smooth function. In particular, we aim to approximate the function 
\[f(u) = \sin(\pi u) \exp(-2u) + \cos(4\pi u),\]
in a basis of the first $25$ Chebyshev polynomials, given the right-hand side $\vec b$ with entries $b_i = f(u_i) + \mathcal N(0, 0.04)$ at $m = 10^6$ equispaced points $u_i \in [-1, 1]$, where $\mathcal N(0, 0.04)$ denotes i.i.d.\ realizations of a mean-$0$ normal distribution with variance $0.04$ (standard deviation $0.2$). We compare BORK against TARK in this task and plot the relative error of each algorithm over $N=10^7$ iterations, averaging over $3$ independent runs of each method. Both methods start from $\vec x_0 = \vec 0$, and BORK uses $\kappa = \kappa(\vec A)$ and $\gamma_0 = \gamma^*$. 
 
Parameters for TARK were chosen as in the corresponding experiment of~\cite{TARK2025}. The TARK curve starts at $t_b=10^3$ iterations because TARK produces an estimate only after its burn-in period. In contrast to TARK, the iterates of our method themselves converge to the least-squares solution $\vec x^*$, rather than the average of the iterates converging to $\vec x^*$. We note that the asymptotic results in Section~\ref{sec:tark_comparison} compare upper bounds on expected squared errors, not the errors themselves, and apply only in the asymptotic regime where the bounds decay like $1/k$; the error prior to this decay regime may differ between methods.

\subsection{Parameter Choice and Convergence}\label{sec:parameter_estimation}
The convergence results jointly established by Theorem~\ref{thm:mainresult} and Corollary~\ref{cor:gammalong} require that the user-provided parameters $\gamma_0$ and $\kappa$ satisfy the bounds 
\[
    \kappa \geq  \kappa(\vec A) \quad \text{and}\quad \gamma_0 \geq \gamma^* := \frac{\|\vec x_0 - \vec x^*\|_2^2 \|\vec A\|_F^2}{\|\vec b - \vec A\vec x^*\|_2^2}.
\]
The parameter $\kappa$ is meant to be an approximation of the Demmel condition number $\kappa(\vec A) = \|\vec A\|_F/\sigma_n$. By Corollary~\ref{cor:gammalong}, the long-time decay of $\EE\|\vec x_k - \vec x^*\|_2^2$ is bounded above by a term involving $\kappa^4$, and it follows that over-estimation of $\kappa(\vec A)$ can appreciably weaken the convergence guarantee. We assume the quantity $\|\vec A\|_F^2$ is known (otherwise the row-selection probabilities in Algorithm~\ref{alg:BORK} could not be computed), so estimation of $\kappa(\vec A)$ reduces to approximation of the smallest singular value $\sigma_n > 0$ of $\vec A$. To guarantee $\kappa \geq \kappa(\vec A)$, one must use a lower bound for $\sigma_n$.
 
The parameter $\gamma_0$, on the other hand, is significantly more forgiving. Over-estimating $\gamma^*$ by a factor $M \geq 1$ costs only about $\kappa^2\ln M$ additional iterations. Indeed, let $(\gamma_k)$ and $(\gamma_k')$ be generated by the recursion of Algorithm~\ref{alg:BORK} with the same $\kappa > 1$ and with initial values $\gamma_0 > 0$ and $\gamma_0' = M\gamma_0$, and write $\gamma_{k+1} = \varphi(\gamma_k)$, where $\varphi(g) = g - \kappa^{-2}g^2/(g + \kappa^2)$. The map $\varphi$ is increasing, since $\varphi'(g) \geq 1 - \kappa^{-2} > 0$, and $\varphi(g)/g = 1 - \kappa^{-2}g/(g+\kappa^2)$ is decreasing in $g$, so $\varphi(sg) \leq s\varphi(g)$ for all $s \geq 1$. Let $c = 1 - \kappa^{-2}$, $j = \lceil \kappa^2\ln M\rceil$, and $s = 1 + \kappa^2/\gamma_0$. Applying \eqref{eq:envelope} to $(\gamma_k')$ gives $\gamma_j' \leq c^jM\gamma_0 + \kappa^2 \leq \gamma_0 + \kappa^2 = s\gamma_0$, since $c^j \leq e^{-j/\kappa^2} \leq 1/M$. Inducting on $k$ with the two properties of $\varphi$ then yields
\[
\gamma'_{j+k} \leq \left(1 + \frac{\kappa^2}{\gamma_0}\right)\gamma_k \qquad \text{for all } k \geq 0.
\]
That is, over-estimating $\gamma_0$ by a factor $M$ delays the bound by at most $\lceil\kappa^2\ln M\rceil$ iterations, at the cost of a factor $1 + \kappa^2/\gamma_0$, which is close to $1$ whenever $\gamma_0 \gg \kappa^2$. 
 
\begin{figure}[!htbp]
    \centering
    \includegraphics[width=0.9\textwidth]{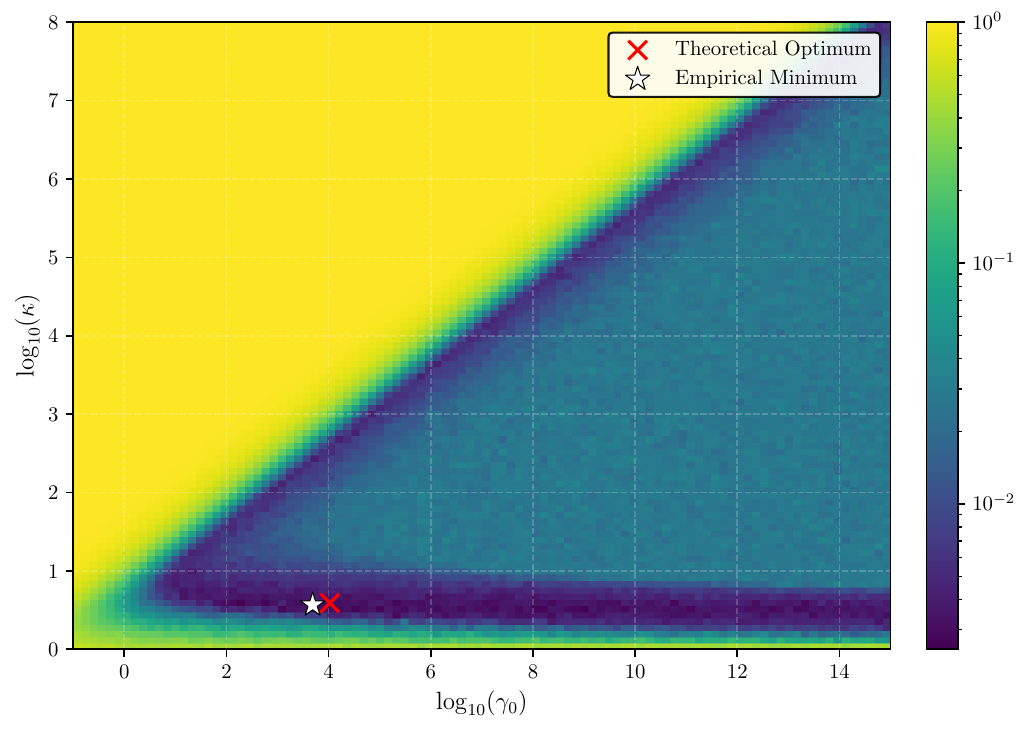}
    \caption{Mean of $\sqrt{\err_{\text{rel}}(N)} = \|\vec x_N - \vec x^*\|_2/\|\vec x^*\|_2$ after $N = 1000$ iterations for logarithmically spaced parameters $\gamma_0$ and $\kappa$, with the theoretically optimal pair $(\gamma^*, \kappa(\vec A))$ (cross) and the empirically observed minimizing pair (star).}
    \label{fig:heatmap}
\end{figure}

The following experiment illustrates this claim. With $m = 200$ and $n = 10$, we generate $\vec A$ and $\vec b$ as in Section~\ref{sec:simple}, but with noise variance $10^{-2}$, and run BORK, started from $\vec x_0 = \vec 0$, with combinations of parameters $\kappa$ and $\gamma_0$. For each pair of $
\kappa$ and $\gamma_0$, where $\kappa$ takes $100$ logarithmically spaced values between $10^0$ and $10^8$ and $\gamma_0$ takes $100$ logarithmically spaced values between $10^{-1}$ and $10^{15}$, we allow BORK to perform $N=1000$ iterations and average the square root of its final relative error, $\sqrt{\err_{\text{rel}}(N)} = \|\vec x_N - \vec x^*\|_2 / \|\vec x^*\|_2$, over $5$ runs, in order to account for differences in row-order selection between runs. The results of the experiment are shown in Figure~\ref{fig:heatmap}.
 
The dark band near the bottom of Figure~\ref{fig:heatmap} shows that, for a well-approximated $\kappa \approx \kappa(\vec A)$, the parameter $\gamma_0$ may be extremely over-estimated without significantly affecting the final estimation accuracy. By contrast, for any fixed $\gamma_0$, an over-estimate of $\kappa(\vec A)$ can significantly reduce the effectiveness of the algorithm. In the worst case, when $\kappa(\vec A)$ is severely over-estimated, the algorithm makes virtually no progress towards the solution. However, we note that over-estimation of $\kappa(\vec A)$ by the orders of magnitude required to cause stagnation of the algorithm is unlikely to happen in practice. The boundary of the yellow region is approximately the line $\gamma_0 = \kappa^2$: when $\gamma_0 \ll \kappa^2$, the first learning rate $\alpha_0 \approx \gamma_0/\kappa^2$ is tiny and the method barely moves within $1000$ iterations. The strip at the very bottom of the figure has $\kappa < \kappa(\vec A)$, where Theorem~\ref{thm:mainresult} does not apply. 
 
\subsection{Irregular Sampling}\label{sec:irregular_sampling}
We finish with a variation of the experiment in Section~\ref{sec:exp2}. We seek to approximate a periodic function given noisy samples taken at irregularly (rather than regularly) spaced points in the function's domain, a problem which motivated Strohmer and Vershynin's original RK algorithm~\cite{feichtinger1992, vershynin2009}.
Let 
\begin{equation}\label{eq:periodic_function_def}
f(u) = \exp(\sin(2\pi u)) + \frac{\cos^3(6\pi u)}{2} + \left|\sin(\pi u) \right|, \quad u\in[0, 1).
\end{equation}
Draw $m=10^6$ random points $u_1, \ldots, u_m$ independently and uniformly in $[0, 1)$. We are given access to $f(u_i) + \epsilon_i$, where $\epsilon_i$ are i.i.d.\ normal with mean $0$ and variance $0.04$. We seek to approximate \eqref{eq:periodic_function_def} by a trigonometric polynomial of degree $25$,
\begin{equation}\label{eq:trig_polynomial}
p(u) = x_1 + \sqrt{2} \sum_{j=1}^{25} \left(x_{j+1}\cos(2\pi j u) + x_{26 + j}\sin(2\pi j u)\right),
\end{equation}
with $n = 2\cdot 25 + 1 = 51$ coefficients. Converting to matrix form, we seek the least-squares solution $\vec x^*$ to the overdetermined system $\vec A\vec x = \vec b$, where the $i$-th row of $\vec A$ is given by
\begin{equation}\label{eq:A_ith_row}
\vec a_i^\top = \begin{bmatrix} 1 & \sqrt{2}\,\vec c(u_i)^\top & \sqrt{2}\,\vec s(u_i)^\top \end{bmatrix},
\end{equation}
with $\vec c(u), \vec s(u) \in \RR^{25}$ having entries $c_j(u) = \cos(2\pi j u)$ and $s_j(u) = \sin(2\pi j u)$ for $j = 1, \ldots, 25$.
Since the target function \eqref{eq:periodic_function_def} is not a trigonometric polynomial, the system is inconsistent even without the added noise. Each row of $\vec A$ satisfies $\|\vec a_i\|_2^2 = n$, so norm-squared row sampling reduces to uniform sampling and $\|\vec A\|_F^2 = mn$.
 
\begin{figure}[!htbp]
    \centering
    \includegraphics[width=0.8\textwidth]{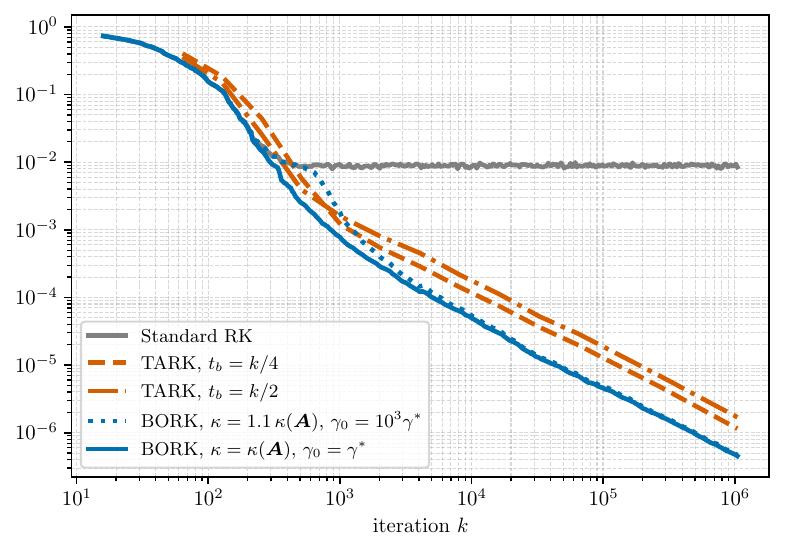}
    \caption{Mean relative error over $20$ runs for Fourier fitting from irregular samples, comparing BORK with exact and misspecified parameters against RK and TARK ($t_b = t/4$, $t/2$).}
    \label{fig:fourier_BORK_vs_TARK}
\end{figure}

In the experiment, all methods start from the initial guess $\vec x_0 = \vec 0$. We run BORK twice: once with the parameters of Theorem~\ref{thm:mainresult}, $\kappa=\kappa(\vec A)$ and $\gamma_0 = \gamma^*$, and once to simulate an imprecise estimation of $\kappa(\vec A)$ and $\gamma^*$ by selecting $\kappa = 1.1\kappa(\vec A)$ and $\gamma_0 = 10^3 \gamma^*$. We compare against standard RK and TARK. For TARK's settings, we run twice using a burn-in period on each extreme end of the authors' recommendations~\cite{TARK2025}, $t_b = t/4$ and $t_b = t/2$, where $t$ is the total number of iterations. Since the burn-in depends on $t$, we run TARK separately for each $t\in\{2^6, 2^7, \ldots, 2^{20}\}$. By contrast, both BORK and RK produce an iterate at every $k$. Within each run, all methods use the same sequence of sampled rows, and we report the relative error for each $k$, averaged over $20$ independent runs. The results are shown in Figure~\ref{fig:fourier_BORK_vs_TARK}.
 
BORK with exact parameters yields the most accurate approximation at all time steps, while the misspecified variant using $\kappa=1.1\kappa(\vec A)$ and $\gamma_0 = 10^3\gamma^*$ achieves nearly identical performance given enough iterations. The cost of over-estimating $\gamma^*$ by three orders of magnitude is visible as a brief plateau between $k=10^2$ and $k=10^3$ iterations at the same convergence horizon as standard RK. Both variants of TARK converge towards $\vec x^*$ as $k\to\infty$, but do not outperform BORK on this task.

\section{Proofs of Theorems and Corollaries}\label{sec:allproofs}
 
The proofs for the main result, Theorem~\ref{thm:mainresult}, along with its corollaries, are presented here.
 
\subsection{Proof of Theorem~\ref{thm:mainresult}}\label{sec:mainproof}
 
Let $\vec A\in \RR^{m\times n}$ have full column rank, with $m \geq n$ and rows $\vec a_i^\top$ for $i=1, \ldots, m$, and let $\vec b\in \RR^m$ be any vector not in the range of $\vec A$. Let $\vec x_0\in \mathbb R^n$ be an arbitrary initial guess for the least-squares solution $\vec x^*$. Let $\sigma_n$ be the smallest singular value of $\vec A$. Denote by $\vec r^* := \vec b - \vec A\vec x^* = (r_1, r_2, \ldots, r_m)^\top$ the least-squares residual of the given problem and assume $\vec r^*\neq \vec 0$ to avoid the case where $\vec A\vec x = \vec b$ is consistent. Suppose the iterates $\vec x_k$ are generated for $k=0, 1, 2, \ldots$ by 
\[
\vec x_{k+1} = \vec x_k + \alpha_k\frac{b_{i_k} - \aik^\top \vec x_k}{\|\aik\|_2^2} \aik,
\]
where $\alpha_k \in [0, 2]$ is deterministic and independent of the history of row selections $i_0, i_1, \ldots, i_{k-1}$, and $i_k\in \{1, \ldots, m\}$ is a random row index selected at step $k$ with probability proportional to $\|\aik\|_2^2$. Let $\vec e_k := \vec x_k - \vec x^*$ be the error vector in the $k$-th iteration. We leave $\alpha_k$ as a variable to be chosen below. Throughout, $\kappa$ and $\gamma_0$ denote the input parameters of Algorithm~\ref{alg:BORK} with 
\begin{equation}\label{eq:parameter_assumptions}
\kappa \geq \kappa(\vec A) \qquad \text{and}\qquad \gamma_0 \geq \gamma^* := \frac{\|\vec x_0 - \vec x^*\|_2^2 \|\vec A\|_F^2}{\|\vec b - \vec A\vec x^*\|_2^2}.
\end{equation}
 
Subtracting $\vec x^*$ from each side of the update rule gives 
\begin{equation*}
    \vec e_{k+1} = \vec e_k + \alpha_k \frac{b_{i_k} - \vec a_{i_k}^\top \vec x_k}{\|\aik\|_2^2}\aik = \vec e_k + \alpha_k \frac{(b_{i_k} - \aik^\top \vec x^*) - (\aik^\top \vec x_k - \aik^\top \vec x^*)}{\|\aik\|_2^2}\aik.
\end{equation*}
Expanding $\|\vec e_{k+1}\|_2^2$ gives
\begin{align*}
\|\vec e_{k+1}\|_2^2 - \|\vec e_k\|_2^2 &= 2\alpha_k \frac{r_{i_k} - \aik^\top \vec e_k}{\|\aik\|_2^2}(\aik^\top \vec e_k) + \alpha_k^2 \frac{(r_{i_k} - \aik^\top \vec e_k)^2}{\|\aik\|_2^2} \\
&= 2\alpha_k \frac{r_{i_k}\aik^\top \vec e_k - (\aik^\top \vec e_k)^2}{\|\aik\|_2^2} + \alpha_k^2 \frac{ (r_{i_k})^2 - 2r_{i_k}\aik^\top \vec e_k  + (\aik^\top \vec e_k)^2  }{\|\aik\|_2^2} \\
&= \alpha_k^2 \frac{(r_{i_k})^2}{\|\aik\|_2^2} + (-2\alpha_k + \alpha_k^2) \frac{(\aik^\top \vec e_k)^2}{\|\aik\|_2^2} + (2\alpha_k - 2\alpha_k^2)\frac{r_{i_k}\aik^\top \vec e_k}{\|\aik\|_2^2}.
\end{align*}
Let $\mathbb E_{i_0, \ldots, i_{k-1}}$ denote the expectation conditioned on the random indices $i_0, \ldots, i_{k-1}$. Taking the conditional expectation on each side yields
\[
\begin{aligned}
    \mathbb{E}_{i_0,\ldots, i_{k-1}}&\left[\|\vec e_{k+1}\|_2^2 - \|\vec e_k\|_2^2\right] \\
    &= \sum_{j=1}^m \frac{\|\vec a_j\|_2^2}{\|\vec A\|_F^2} \left( \frac{\alpha_k^2 (r_j)^2 + (-2\alpha_k + \alpha_k^2) (\vec a_j^\top \vec e_k)^2 + (2\alpha_k - 2\alpha_k^2) r_{j}\vec a_j^\top \vec e_k}{\|\vec a_j\|_2^2} \right) \\
    &= \frac{1}{\|\vec A\|_F^2} \sum_{j=1}^m \Big( \alpha_k^2 r_j^2 + (-2\alpha_k + \alpha_k^2)(\vec a_j^\top \vec e_k)^2 + (2\alpha_k - 2\alpha_k^2)r_j \vec a_j^\top \vec e_k \Big).
\end{aligned}
\]
Inspecting the terms in the summand, we note that $\sum_j r_j^2 = \|\vec b - \vec A \vec x^*\|_2^2$ by definition of the least-squares residual, $\sum_j r_j(\vec a_j^\top \vec e_k) = (\vec A\vec e_k)^\top \vec r^* = 0$ since $\vec r^* \perp \range(\vec A)$, and $\sum_j (\vec a_j^\top \vec e_k)^2 = \|\vec A\vec e_k\|_2^2$. 
Substituting the identities into the calculation of the expectation, we have 
\begin{equation}\label{eq:alpha02}
    \EE_{i_0,\ldots, i_{k-1}} \left[\|\vec e_{k+1}\|_2^2 - \|\vec e_k\|_2^2 \right]=  \alpha_k^2\frac{\|\vec b - \vec A\vec x^*\|_2^2}{\|\vec A\|_F^2} - (2\alpha_k - \alpha_k^2)\frac{\|\vec A \vec e_k\|_2^2}{\|\vec A\|_F^2}. 
\end{equation}
\begin{remark}[Cancellation of the cross term]\label{rmk:cancellation}
    The cross term vanishes for two reasons acting together. The row-sampling probability $\|\vec a_j\|_2^2 / \|\vec A\|_F^2$ cancels the normalization present in the update rule, and the normal equations $\vec A^\top \vec r^* = \vec 0$ then make the remaining sum vanish. Neither property alone is sufficient. With uniform row sampling, the expected cross term is proportional to $(\vec r^*)^\top \vec D^{-1}\vec A\vec e_k$ with $\vec D = \operatorname{diag}(\|\vec a_1\|_2^2,\ldots,\|\vec a_m\|_2^2)$, and then relaxed RK with a decaying learning rate schedule converges to the minimizer of $\sum_j (\vec a_j^\top\vec x - b_j)^2/\|\vec a_j\|_2^2$ instead of the least-squares minimizer $\vec x^*$.
\end{remark}
Recall the well-known bound $\|\vec A\vec x\|_2^2\geq \sigma_n^2\|\vec x\|_2^2$ for all $\vec x$, where $\sigma_n > 0$ is the smallest singular value of $\vec A$. Additionally, as $\alpha_k\in[0, 2]$, it follows that $2\alpha_k - \alpha_k^2 \geq 0$, so applying the inequality to \eqref{eq:alpha02} gives 
\[
    \EE_{i_0,\ldots, i_{k-1}} \left[\|\vec e_{k+1}\|_2^2 - \|\vec e_k\|_2^2 \right] \leq \alpha_k^2\frac{\|\vec b - \vec A\vec x^*\|_2^2}{\|\vec A\|_F^2} - (2\alpha_k - \alpha_k^2)\frac{\sigma_n^2\|\vec e_k\|_2^2}{\|\vec A\|_F^2}.
\]
Expanding the left-hand side and recalling $\EE_{i_0, \ldots, i_{k-1}} \|\vec e_k\|_2^2 = \|\vec e_k\|_2^2$ since $\vec e_k$ is determined by $i_0, \ldots, i_{k-1}$, we have with some rearrangement of terms 
\begin{align}
    \EE_{i_0, \ldots, i_{k-1}}\|\vec e_{k+1}\|_2^2 &\leq \|\vec e_k\|_2^2 - (2\alpha_k - \alpha_k^2)\frac{\sigma_n^2}{\|\vec A\|_F^2} \|\vec e_k\|_2^2 + \alpha_k^2 \frac{\|\vec b - \vec A\vec x^*\|_2^2}{\|\vec A\|_F^2} \label{eq:tomin1} \\
    &\leq \|\vec e_k\|_2^2\left(1 - (2\alpha_k - \alpha_k^2)\kappa^{-2}\right) + \alpha_k^2\frac{\|\vec b - \vec A\vec x^*\|_2^2}{\|\vec A\|_F^2}\label{eq:tomin},
\end{align}
where the final inequality uses $\sigma_n^2 / \|\vec A\|_F^2 = \kappa(\vec A)^{-2} \geq \kappa^{-2}$ and $2\alpha_k - \alpha_k^2 \geq 0$.
For brevity, we introduce the shorthand
\[
q_i := 1 - (2\alpha_i - \alpha_i^2)\kappa^{-2}, 
\]
and recall $\lambda^2$ from \eqref{eq:lambda_def}.
We note that $q_i \geq 0$ for all $i$ because $2\alpha_i - \alpha_i^2 = 1 - (1 - \alpha_i)^2 \leq 1$ and $\kappa^{-2} \leq 1$, and so $(2\alpha_i - \alpha_i^2)\kappa^{-2} \leq 1$.
Rewriting \eqref{eq:tomin} in terms of this notation yields 
\begin{equation*}
    \EE_{i_0, \ldots, i_{k-1}} \|\vec e_{k+1}\|_2^2 \leq \|\vec e_k\|_2^2 q_k + \alpha_k^2 \lambda^2.
\end{equation*}
Taking the full expectation on each side and recalling $\EE \EE_{i_0, \ldots, i_{k-1}}[\cdot] = \EE[\cdot]$ by the law of total expectation, we have 
\begin{equation}\label{eq:prerecursive}
\EE \|\vec e_{k+1}\|_2^2 \leq \EE \|\vec e_k\|_2^2 q_k + \alpha_k^2 \lambda^2.
\end{equation}
Dividing each side by $\lambda^2$ yields 
\begin{equation}\label{eq:normedinequality}
\frac{\EE\|\vec e_{k+1}\|_2^2}{\lambda^2} \leq \left( \frac{\EE \|\vec e_k\|_2^2}{\lambda^2} \right)q_k + \alpha_k^2.
\end{equation}
We define a sequence $(\gamma_k)$ for $k=0,1,2,\ldots$ with initial condition
\begin{equation}\label{eq:gammainit}
\gamma_0 \geq \gamma^* = \frac{\|\vec e_0\|_2^2}{\lambda^2},
\end{equation}
and update rule
\begin{equation}\label{eq:gammarecursion}
\gamma_{k+1} := q_k \gamma_k + \alpha_k^2. 
\end{equation}
 
We wish to minimize $\gamma_{k+1}$ with respect to $\alpha_k$ subject to $\alpha_k\in [0, 2]$ in the update rule. We will do so by determining the critical points of $\gamma_{k+1}$ with respect to $\alpha_k$. By substituting the definition of $q_k$ into the right-hand side of \eqref{eq:gammarecursion} and solving for $\alpha_k$ in the equation 
\begin{equation*}
\partial_{\alpha_k}\gamma_{k+1} = \partial_{\alpha_k}\left[ \gamma_k\left(1 - (2\alpha_k - \alpha_k^2)\kappa^{-2}\right) + \alpha_k^2  \right] = 0,
\end{equation*}
routine calculus yields the solution 
\begin{equation}\label{eq:optimalalphak}
    \alpha_k = \frac{\gamma_k \kappa^{-2}}{\gamma_k \kappa^{-2} + 1}.
\end{equation}
Clearly, $0<\alpha_k<1$ (since $\gamma_k > 0$, see Corollary~\ref{lem:gammaconvergence}), so the assumption $\alpha_k\in[0,2]$ is justified. Since $\gamma_{k+1}$ is a convex quadratic in $\alpha_k$, this critical point minimizes $\gamma_{k+1}$. We can simplify the expression for $\gamma_{k+1}$ in \eqref{eq:gammarecursion} with some algebra. Note that by \eqref{eq:optimalalphak}, we have the useful identity
\begin{equation}\label{eq:rearrange}
\alpha_k\left(\gamma_k \kappa^{-2} + 1\right) = \gamma_k \kappa^{-2},
\end{equation}
which we use below. 
Expanding the definition of $\gamma_{k+1}$ in \eqref{eq:gammarecursion} and grouping by powers of $\alpha_k$ yields
\begin{align}
    \gamma_{k+1} &= \gamma_k - 2\gamma_k\kappa^{-2} \alpha_k + (\gamma_k\kappa^{-2} + 1) \alpha_k^2 \nonumber \\
    &= \gamma_k - 2\gamma_k\kappa^{-2} \alpha_k + \left(\alpha_k(\gamma_k\kappa^{-2} + 1)\right)\alpha_k \nonumber \\
    &= \gamma_k - \gamma_k\kappa^{-2} \alpha_k \label{eq:usessub} \\
    &= \gamma_k\left(1 - \kappa^{-2}\alpha_k\right), \label{eq:simpleg}
\end{align}
where \eqref{eq:usessub} is derived with explicit use of \eqref{eq:rearrange}. That is, when $\alpha_k$ is chosen to minimize $\gamma_{k+1}$, the update rule \eqref{eq:gammarecursion} takes the special form \eqref{eq:simpleg}. From here on, we will assume $\alpha_k$ is chosen by \eqref{eq:optimalalphak} for each $k \geq 0$.
We claim the inequality 
\begin{equation}\label{eq:desiredinequality}
    \EE\|\vec e_k\|_2^2 \leq \lambda^2 \gamma_k 
\end{equation}
holds for all $k=0, 1, 2, \ldots$. For $k = 0$, \eqref{eq:gammainit} gives 
\[
\EE\|\vec e_0\|_2^2=\|\vec e_0\|_2^2=\lambda^2\gamma^* \leq \lambda^2 \gamma_0,
\]
so the base case holds. 
Now assume \eqref{eq:desiredinequality} holds for some particular $k\in \ZZ_{\geq 0}$. From the established inequality \eqref{eq:normedinequality}, we have
\[
\frac{\EE\|\vec e_{k+1}\|_2^2}{\lambda^2} \leq \left(\frac{\EE\|\vec e_k\|_2^2}{\lambda^2}\right)q_k + \alpha_k^2.
\]
Since $q_k \geq 0$, we may apply the induction hypothesis \eqref{eq:desiredinequality} to the parenthesized term, which yields 
\[
\frac{\EE\|\vec e_{k+1}\|_2^2}{\lambda^2} \leq \gamma_k q_k + \alpha_k^2,
\]
the right-hand side of which is exactly $\gamma_{k+1}$ by definition \eqref{eq:gammarecursion}; substituting $\gamma_{k+1}$ and multiplying through by $\lambda^2$ yields
\begin{equation}\label{eq:proven}
    \EE\|\vec e_{k+1}\|_2^2 \leq \lambda^2 \gamma_{k+1} = \frac{\|\vec b - \vec A\vec x^*\|_2^2}{\|\vec A\|_F^2} \gamma_{k+1}.
\end{equation}
By induction, inequality \eqref{eq:desiredinequality} holds for all $k=0, 1, 2, \ldots$. In the special case $\gamma_0 = \gamma^*$, it follows that $\lambda^2=\|\vec e_0\|_2^2/\gamma_0$, so the right-hand side of \eqref{eq:desiredinequality} is exactly 
\[
\left(\frac{\gamma_k}{\gamma_0}\right) \|\vec e_0\|_2^2 = \left(\frac{\gamma_k}{\gamma_0}\right) \|\vec x_0 - \vec x^*\|_2^2.
\]
This completes the proof. \hfill $\square$

\bigskip

\subsection{Proof of Corollary~\ref{lem:gammaconvergence}}\label{prf:gammaconvergence}
Given some $\gamma_0 > 0$ and $\kappa > 1$, recall the recursive definition of the sequence $(\gamma_k)$, 
\[
\alpha_k := \frac{\gamma_k \kappa^{-2}}{\gamma_k \kappa^{-2}+ 1}\quad \text{and} \quad \gamma_{k+1} := \gamma_k \left(1 - \kappa^{-2} \alpha_k\right).
\]
We show by induction that $\gamma_k > 0$ and $\gamma_{k + 1} < \gamma_k$ for all $k$. Suppose $\gamma_k > 0$, which holds for $k = 0$ by assumption. Then $\alpha_k\in (0, 1)$, and since $\kappa > 1$, we have $\kappa^{-2}\in(0,1)$, and therefore $1 - \kappa^{-2}\alpha_k \in (0,1)$. It then follows that $0 < \gamma_{k+1} = \gamma_k(1 - \kappa^{-2}\alpha_k) < \gamma_k$, which closes the induction.
 
Since $\gamma_k$ is decreasing and bounded below by $0$, it must converge to some limit, 
\[
\lim_{k\to\infty} \gamma_k = \ell \geq 0.
\]
Suppose for the sake of contradiction that $\ell > 0$. Then, the sequence of $\alpha_k$ converges, 
\[
\lim_{k\to\infty}\alpha_k = \frac{\kappa^{-2} \ell }{\kappa^{-2} \ell + 1} \in (0, 1),
\]
and therefore 
\[
\lim_{k\to\infty} (\gamma_{k+1} - \gamma_k) = \lim_{k\to\infty} -\kappa^{-2}\alpha_k \gamma_k = -\kappa^{-2} \left(\frac{\kappa^{-2} \ell}{\kappa^{-2} \ell + 1}\ell  \right) < 0.
\]
But $\gamma_k$ converges and so 
\[
\lim_{k\to\infty}(\gamma_{k+1}-\gamma_k) = 0,
\]
a contradiction. We conclude $\ell = 0$, which completes the proof. \hfill $\square$

\subsection{Proof of Corollary~\ref{cor:gammashort}} \label{prf:gammashort}
 
We will use the notation and shorthand established in earlier proofs. Let $\epsilon > 0$ be arbitrary and assume the parameters $\gamma_0 > 0$ and $\kappa > 1$ satisfy the inequality
\begin{equation}\label{eq:kgineq}
    \frac{\kappa^2}{\epsilon} < \gamma_0.
\end{equation}
First, we claim that, for $k = 0, 1, 2, \ldots$, 
\begin{equation}\label{eq:gamma_affine_form}
\gamma_{k+1} = c \gamma_k + \alpha_k, \quad c:=(1 - \kappa^{-2}).
\end{equation}
Recall the recursive definition of the sequence $(\gamma_k)$, 
\begin{equation}\label{eq:altrecursion}
\alpha_k = \frac{\kappa^{-2}\gamma_k}{\kappa^{-2}\gamma_k + 1} \quad \text{and}\quad \gamma_{k+1} = \gamma_k\left(1 - \kappa^{-2}\alpha_k\right).
\end{equation}
Rearranging the definition of $\alpha_k$ yields $\alpha_k(1 + \kappa^{-2}\gamma_k) = \kappa^{-2}\gamma_k$, and therefore 
\begin{equation}
    \kappa^{-2}\gamma_k \alpha_k = \kappa^{-2}\gamma_k - \alpha_k.
\end{equation}
Substituting into the expression for $\gamma_{k+1}$ yields the identity 
\[
    \gamma_{k+1} = \gamma_k - \kappa^{-2}\gamma_k \alpha_k = \gamma_k - (\kappa^{-2}\gamma_k - \alpha_k) = (1 - \kappa^{-2})\gamma_k + \alpha_k,
\]
the right-hand side of which is clearly greater than $c\gamma_k$ since $\alpha_k > 0$. That is, $c\gamma_k \leq \gamma_{k+1}$. Iterating this bound immediately yields
\[
c^k\gamma_0 \leq \gamma_k, \quad \text{ for } k=0,1,2,\ldots,
\]
which establishes the lower bound as claimed in the statement of the corollary. 
 
We now wish to prove the upper bound
\begin{equation}
    \gamma_k \leq (1 + \epsilon)c^k \gamma_0
\end{equation}
for $k$ in the iteration window 
\[
0 \leq k \leq (\kappa^2 - 1) \ln\left( \frac{\epsilon\gamma_0}{\kappa^2} \right) =: K_{\epsilon}.
\]
As an intermediate step, we will first prove 
\begin{equation}\label{eq:envelope}
    \gamma_k \leq c^k \gamma_0 + \kappa^2 (1 - c^k) \leq c^k\gamma_0 + \kappa^2.
\end{equation}
Focusing on the left inequality in \eqref{eq:envelope}, the base case $k=0$ holds trivially as each side is equal to $\gamma_0$. Now assume the inductive hypothesis
\begin{equation}\label{eq:inducthyp}
    \gamma_k \leq c^k \gamma_0 + \kappa^2 (1 - c^k)
\end{equation}
for some $k$. Combining the fact $\alpha_k \in (0, 1)$ for all $k$ and the form of $\gamma_{k+1}$ in \eqref{eq:gamma_affine_form}, it holds 
\begin{equation}\label{eq:additional}
    \gamma_{k+1} \leq c\gamma_k + 1.
\end{equation}
Since $c > 0$, we can multiply each side of \eqref{eq:inducthyp} by $c$ and add $1$. Then, combining with \eqref{eq:additional}, it follows 
\begin{equation}\label{eq:subb}
    \gamma_{k+1} \leq c\gamma_k + 1 \leq c^{k+1}\gamma_0 + \kappa^2 c (1 - c^k) + 1.
\end{equation}
Now note $\kappa^2c = \kappa^2 - 1$, and therefore 
\begin{align}
    \kappa^2 c(1 - c^k) + 1 &= (\kappa^2 - 1)(1 - c^k) + 1 \label{eq:ident}\\
    &= \kappa^2 - (\kappa^2 - 1) c^k \nonumber\\
    &= \kappa^2 - \kappa^2 c^{k+1}, \nonumber
\end{align}
where the final equality again uses the identity $\kappa^2 c = \kappa^2 - 1$. Substituting the identity \eqref{eq:ident} into the rightmost expression in \eqref{eq:subb} yields the inequality 
\begin{equation}
    \gamma_{k+1} \leq c^{k+1} \gamma_0 + \kappa^2(1 - c^{k+1}),
\end{equation}
which justifies the left inequality in \eqref{eq:envelope} after completing the induction.
The right inequality in \eqref{eq:envelope} holds since $\kappa^2 c^k > 0$, and therefore $\kappa^2 (1 - c^k) \leq \kappa^2$.
 
We now prove a useful inequality, 
\begin{equation}\label{eq:logc}
    \ln \left(1 -\kappa^{-2}\right) \geq -\frac{1}{\kappa^2 - 1}.
\end{equation}
Let $f\colon [0, 1)\to \RR$ be defined by 
\begin{equation*}
    f(x) = \ln(1 - x) + \frac{x}{1 - x}.
\end{equation*}
Then, $f(0) = 0$, and $f$ has derivative 
\begin{equation*}
    f'(x) = -\frac{1}{1-x} + \frac{1}{(1 - x)^2} = \frac{x}{(1 - x)^2},
\end{equation*}
which is clearly nonnegative on $[0, 1)$. Therefore, $f\geq 0$ on $[0, 1)$, and equivalently, 
\[
\ln(1 - x) \geq -\frac{x}{1-x}.
\]
Taking $x = \kappa^{-2}$ yields \eqref{eq:logc} as claimed. 
 
Now suppose 
\begin{equation}
    0\leq k\leq (\kappa^2 - 1) \ln\left( \frac{\epsilon\gamma_0}{\kappa^2} \right).
\end{equation}
Applying \eqref{eq:logc} and using that the map $t \mapsto \exp(-t / (\kappa^2 - 1))$ is decreasing along with $k \leq K_\epsilon$, we have 
\begin{align}
    c^k &= \exp\left(k \ln c\right) \nonumber\\ 
    &\geq \exp\left(-\frac{k}{\kappa^2 - 1}\right) \nonumber \\
    &\geq \exp\left(-\frac{K_{\epsilon}}{\kappa^2 - 1}\right) \nonumber \\ 
    &= \frac{\kappa^2}{\epsilon\gamma_0} \label{eq:ck_inequality}.
\end{align}
Rearranging the inequality formed by the first and last terms of \eqref{eq:ck_inequality} yields
\begin{equation}\label{eq:finalsub}
    \kappa^2 \leq \epsilon c^k \gamma_0.
\end{equation}
Finally, substituting \eqref{eq:finalsub} into \eqref{eq:envelope} gives 
\begin{equation}
    \gamma_k \leq c^k \gamma_0 + \kappa^2 \leq c^k \gamma_0 + \epsilon c^k \gamma_0 = (1 + \epsilon) c^k \gamma_0,
\end{equation}
which is precisely the upper bound claimed in the statement of the corollary. This completes the proof. \hfill $\square$

\subsection{Proof of Corollary~\ref{cor:gammalong}} \label{prf:gammalong}
 
Recall the definitions of $\alpha_k$ and $\gamma_k$, 
\[
\alpha_k := \frac{\kappa^{-2}\gamma_k}{\kappa^{-2}\gamma_k + 1} \quad \text{and} \quad \gamma_{k+1} := \gamma_k(1 - \kappa^{-2}\alpha_k).
\]
Starting with the recursive update rule $\gamma_{k+1}$, by definition of $\alpha_k$, we have
\begin{equation}\label{eq:rationalform}
    \gamma_{k+1} = \gamma_k - \frac{\kappa^{-4}\gamma_k^2}{1 + \kappa^{-2}\gamma_k}.
\end{equation}
Define the reciprocal sequence $w_k := 1 / \gamma_k$. By Corollary~\ref{lem:gammaconvergence}, the $w_k$ are strictly increasing and diverge towards infinity. Factoring \eqref{eq:rationalform} as \[\gamma_{k+1} = \gamma_k\,\frac{1 + \kappa^{-2}(1 - \kappa^{-2})\gamma_k}{1 + \kappa^{-2}\gamma_k}\] and taking reciprocals gives \[w_{k+1} = w_k\,\frac{w_k + \kappa^{-2}}{w_k + \kappa^{-2}(1 - \kappa^{-2})};\] subtracting $w_k$ from each side yields the difference formula 
\begin{equation}\label{eq:wk_difference}
w_{k+1} - w_k = \frac{\kappa^{-4} w_k}{w_k + \kappa^{-2}(1 - \kappa^{-2})}.
\end{equation}
As $k\to\infty$, $w_k \to\infty$ and the right-hand side above approaches $\kappa^{-4}$. Since $(w_k)$ is strictly increasing and unbounded, applying the Stolz--Ces\`{a}ro theorem (Theorem~\ref{thm:stolzcesaro} in Appendix~\ref{sec:appendix_a}) with $a_k = k$ and $b_k = w_k$ yields the result 
\[
\lim_{k\to\infty} k\gamma_k = \lim_{k\to\infty} \frac{k}{w_k} = \lim_{k\to\infty} \frac{(k+1) - k}{w_{k+1} - w_k} = \kappa^4.
\]
This completes the proof. \hfill $\square$
 
\subsection{Proof of Corollary~\ref{cor:alpha_asymptotics}}
By Corollary~\ref{lem:gammaconvergence}, the sequence $(\gamma_k)$ is decreasing and converges to $0$, and recalling 
\[
\alpha_k := \frac{\kappa^{-2}\gamma_k}{\kappa^{-2}\gamma_k + 1}, 
\]
it immediately follows that $\alpha_k \to 0$ as $k\to \infty$, which completes the first part of the corollary. 
 
We now show $\sum \alpha_k = \infty$. By Corollary~\ref{cor:gammalong}, we know $\gamma_k \sim \kappa^4 / k$, which is equivalent to the statement
\begin{equation}\label{eq:product_form}
k\gamma_k \to \kappa^4 \qquad \text{as } k\to\infty.
\end{equation}
Since $\gamma_k \to 0$ as $k\to \infty$ by Corollary~\ref{lem:gammaconvergence}, combining with \eqref{eq:product_form} yields
\[
k\alpha_k = \frac{k\gamma_k}{\kappa^2 + \gamma_k} \to \frac{\kappa^4}{\kappa^2 + 0} = \kappa^2 \qquad \text{as } k\to\infty,
\]
so $\alpha_k \sim \kappa^2 / k$. By the limit comparison test against $\sum 1/k$, it follows that 
\[
\sum_{k=0}^\infty \alpha_k = \infty
\]
as claimed. \hfill $\square$
 
\subsection{Proof of Corollary~\ref{cor:alphaasymp}}
Let $\vec A$, $\vec b$, $\hat{\vec x}$, $\vec x_0$, $\kappa$, and $\vec\epsilon$ be as in the statement. We first show that, for any iteration index $K$, if $\gamma_K\to\infty$, then $\gamma_{K+1}\to\infty$. Recalling the definitions of $\alpha_k$ and $\gamma_{k+1}$, 
\[
\alpha_k = \frac{\kappa^{-2}\gamma_k}{\kappa^{-2}\gamma_k + 1} \quad \text{and}\quad \gamma_{k+1} = \gamma_k\left(1 - \kappa^{-2}\alpha_k\right),
\]
we can substitute the definition of $\alpha_k$ into the definition of $\gamma_{k+1}$ and write $\gamma_{k+1}$ only in terms of $\gamma_k$ and the constant $\kappa$, yielding 
\begin{equation}\label{eq:gamma_expanded}
\gamma_{k+1} = \gamma_k\left(1 - \kappa^{-2}\frac{\kappa^{-2}\gamma_k}{\kappa^{-2}\gamma_k + 1}\right) = \left(1 - \kappa^{-2}\right)\gamma_k + \frac{\gamma_k}{\gamma_k + \kappa^2}.
\end{equation}
Taking the limit as $\gamma_k\to\infty$ in the right-hand side yields the desired result; the product $(1 - \kappa^{-2})\gamma_k$ diverges towards infinity since $\kappa > 1$ is fixed, and the second term is always in the range $[0, 1)$. That is, for any fixed $k=K$, if $\gamma_K$ diverges to infinity, so does $\gamma_{K+1}$. By starting with $\gamma_0$ and inducting on $k$, it follows that for any fixed iteration count $K$, if $\gamma_0\to\infty$, then $\gamma_K\to\infty$ as well. 
 
Now, supposing $\gamma_K\to \infty$, we have
\[
\lim_{\gamma_K\to\infty} \alpha_K = \lim_{\gamma_K\to\infty} \frac{\kappa^{-2}\gamma_K}{\kappa^{-2}\gamma_K + 1} = 1.
\]
As the system noise $\|(\vec b + \vec\epsilon) - \vec A\vec x_{\vec\epsilon}^*\|_2^2$ converges towards $0$, the associated initialization parameter 
\[
\gamma_0 = \gamma_{\vec\epsilon}^* := \frac{\|\vec x_0 - \vec x_{\vec\epsilon}^*\|_2^2\|\vec A\|_F^2}{\|(\vec b + \vec\epsilon) - \vec A\vec x_{\vec\epsilon}^*\|_2^2}
\]
diverges to $\infty$. Indeed, since $\|\vec x^*_{\vec\epsilon} - \hat{\vec x}\|_2 = \|\vec A^{\dagger}\vec\epsilon\|_2 \leq \|\vec\epsilon\|_2/\sigma_n \to 0$, the numerator of $\gamma^*_{\vec\epsilon}$ tends to $\|\vec x_0 - \hat{\vec x}\|_2^2\|\vec A\|_F^2 > 0$, while the denominator satisfies $\|(\vec b + \vec\epsilon) - \vec A\vec x^*_{\vec\epsilon}\|_2^2 \leq \|(\vec b + \vec\epsilon) - \vec A\hat{\vec x}\|_2^2 = \|\vec\epsilon\|_2^2 \to 0$, since $\vec x^*_{\vec\epsilon}$ minimizes the residual. Hence $\gamma^*_{\vec\epsilon}\to\infty$. Combining with the previous paragraph, as the system noise tends to 0, $\gamma_0$ tends towards infinity, and therefore $\alpha_K$ approaches $1$ for each fixed $K$. This completes the proof. \hfill $\square$
 
\section{Conclusion} \label{sec:conclusion}
In this paper we propose Bound-Optimized Randomized Kaczmarz (BORK), a variation of the relaxed Randomized Kaczmarz (RK) algorithm whose deterministic learning rate schedule minimizes, at each step, an upper bound on the expected squared error of the least-squares approximation. We analyze the resulting bound and show it decays nearly exponentially, at the rate of standard RK for consistent systems, for approximately $(\kappa^2-1)\ln(\gamma_0/\kappa^2)$ iterations. Thereafter, the bound decays like $\mathcal O(1/k)$, so the iterates converge in expectation to the least-squares solution $\vec x^*$ without averaging. Further, as the least-squares residual vanishes, BORK reduces to standard RK. 
 
The main limitation in the practical application of the algorithm is the need for the parameters $\kappa \geq \kappa(\vec A)$ and $\gamma_0 \geq \gamma^*$; the asymptotic behavior is sensitive to $\kappa$ but not to $\gamma_0$. Since the results established in this paper are derived exclusively from implementing a learning rate schedule on top of a standard RK algorithm, future work could investigate how BORK may be combined with other Kaczmarz-like algorithms which do not use a scheduled learning rate, such as Alderman, Luikart, and Marshall's momentum-based RK variation \cite{alderman2024randomized}. It may also be of interest to combine the scheduled learning rate of BORK with quantile-based Kaczmarz methods for inconsistent linear systems, such as those of Haddock, Needell, Rebrova, and Swartworth~\cite{haddock2022quantile}, and of Steinerberger~\cite{steinerberger2023quantile}, in which a small fraction of the entries of $\vec b$ are arbitrarily corrupted, and updates from rows with abnormally large residuals are discarded. Additionally, future work could remove the dependence on a tight upper bound $\kappa \geq \kappa(\vec A)$, for example by estimating the parameters during execution.

 \section*{Acknowledgments}
 The author would like to thank Nicholas Marshall for his guidance and support during this project.
 
 \section*{AI Disclosure}
 The author used Anthropic's Claude Sonnet 5.5 and Opus 5.5 in the preparation of this paper. AI was used for the purpose of proofreading, code generation, and literature review. In particular, Claude Opus 5.5 developed the final numerical experiment, Section~\ref{sec:irregular_sampling}, and assisted in checking the proofs of Theorem~\ref{thm:mainresult} and all corollaries. The central result was conceptualized and proven without the assistance of AI tools. The author has personally verified each AI suggestion. 
 
\appendix
\section{The Stolz--Ces\`{a}ro theorem}\label{sec:appendix_a}
\begin{theorem}[Stolz--Ces\`{a}ro]\label{thm:stolzcesaro}
    Let $(a_n)_{n\in\NN}$ and $(b_n)_{n\in\NN}$ be real sequences and suppose $(b_n)$ is strictly monotone and unbounded, converging towards $\pm\infty$ in $\RR\cup\{\pm\infty\}$. If the limit 
    \[
    \lim_{n\to\infty} \frac{a_{n+1}-a_n}{b_{n+1} - b_n} = L
    \]
    exists with $L\in \RR\cup\{\pm\infty\}$, then 
    \[
    \lim_{n\to\infty} \frac{a_n}{b_n} = L.
    \]
    \end{theorem}
    Informally, the Stolz--Ces\`{a}ro theorem is the discrete analog of L'H\^{o}pital's rule. We use Theorem~\ref{thm:stolzcesaro} without proof. A modern English-language proof can be found in many standard analysis texts, e.g.,~\cite[pp.~85--88]{muresan2009concrete}.

\bibliographystyle{unsrt}
\bibliography{references}
\end{document}